\documentclass[reqno]{amsart}
\usepackage{graphicx,xcolor,tikz,tikz-cd}
\usepackage{amsmath}
\usepackage{amssymb}
\usepackage{amsthm}
\usepackage{hyperref}
\usepackage[english]{babel}
\usepackage{fullpage}
 \usepackage[left]{lineno}
\usepackage{mathrsfs}
\makeatletter
\@namedef{subjclassname@2020}{%
  \textup{2020} Mathematics Subject Classification}
\makeatother

\newtheorem{theorem}{Theorem}[section]
\newtheorem{corollary}[theorem]{Corollary}
\newtheorem{lemma}[theorem]{Lemma}
\newtheorem{proposition}[theorem]{Proposition}
\newtheorem{definition}[theorem]{Definition}
\newtheorem{remark}[theorem]{Remark}
\theoremstyle{definition}
\newtheorem{property}[theorem]{Property}
\newtheorem{example}[theorem]{Example}
\numberwithin{equation}{section}

\newcommand{\R}{\mathbb R}
\newcommand{\Z}{\mathbb Z}
\newcommand{\N}{\mathbb N}

\newcommand{\C}{\mathbb C}

\newcommand{\CS}{{\mathcal S}}

\newcommand{\CW}{\mathcal{W}}

\newcommand{\BP}{{\mathbf P}}

\newcommand{\interior}[1]{{\kern0pt#1}^{\mathrm{o}}}

\begin{document}

\title[Dynamics of Holomorphic Correspondences with Holes]{Dynamics of Holomorphic Correspondences with Holes}
\author{Sathi Trikkadeeri Mana}
\address{Indian Institute of Science Education and Research Thiruvananthapuram, India}
\email{sathitm23@iisertvm.ac.in}

\author{Bharath Krishna Seshadri}
\address{Indian Institute of Science Education and Research Thiruvananthapuram, India}
\email{bharathmaths21@iisertvm.ac.in}

\author{Sharvari Neetin Tikekar}
\address{Dipartimento di Matematica, Universit\`a di Pisa, Italy}
\email{sharvari.tikekar@gmail.com}

% ----------------------------------------------------------------
\begin{abstract}
    In this paper we make one of the first attempts towards the study of dynamics of holomorphic correspondences in the presence of holes. A point 'escapes' if at least one of its associated forward orbits enters the hole, and otherwise, it 'survives'. We analyse escape rate, which is the rate of decay of survival probabilities for open system, through holes of different sizes and shapes. In particular, for holomorphic correspondences induced by rational semigroups belonging to a specific family, we demonstrate how the geometric structure, measure and location of holes, together with the underlying dynamics, give rise to interesting escape phenomena.
\end{abstract}

\thanks{}

\maketitle
\section{Introduction}

A problem of dynamical system with holes was first posed by Pianigiani and Yorke in 1979 while studying dynamics of billiards \cite{PY}. Consider particles moving around on a billiard table with a small hole in it. A particle or a trajectory is said to escape, once it falls into the hole. A fundamental question that arises is regarding the statistical properties of the trajectories of particles in the system. In particular, if $p_n$ denotes the survival probability that a trajectory does not escape until time $n$, what is the rate of decay of $p_n$? {\it Dynamical systems with holes} also known as {\it open dynamical systems} have been studied in some generality till date. The underlying original dynamical system is referred to as the {\it closed system}. \\
% The central philosophy of an open dynamical system governed by a transformation $T$ is to ignore points once their orbits intersect the hole. 

As with closed systems, many results in open dynamics in the beginning, were focused on uniformly hyperbolic systems \cite{CM:97, CMS:94, PY}, to name a few. Some efforts have been made towards understanding open dynamics for logistic map \cite{D:05}, non-linear systems such as intermittent maps of an interval \cite{BT:26, DB:16, MK:16} {\it etc.}, in probabilistic setting of topological Markov chains and subshifts of finite types \cite{ACT:26, BY, CMS:97} {\it etc.}, and in the setting of conformal repellers on Riemannian manifold with Gibbs measure \cite{FP:12}. Most of these works consider systems which admit finite Markov partition. Then, a natural candidate for a hole is {\it Markov hole}, which is an element of the Markov partition of the closed system. It is established in \cite{BY} that for uniformly hyperbolic systems with a Markov hole, the sequence of survival probabilities $\{ p_n\}_{n \ge 0}$ decays exponentially. The exponential rate of decay of $p_n$ is called as the {\it escape rate} of the given hole with respect to the initial probability distribution. \\

To the best of our knowledge, all the works in literature on open dynamics have focused on systems where the underlying dynamics is governed by a transformation, which is a single valued map. In recent times, investigations into dynamics of multi-valued, or set valued maps has gained significant popularity in the community. An important dynamical system in this regard with respect to complex dynamics is that of holomorphic correspondences, which generalises the theory of both rational maps and rational semigroups. A holomorphic correspondence $F$ can be regarded as a multi-valued map with holomorphic local branches. The literature on holomorphic correspondences is extensive, see for instance, \cite{bharali2016dynamics, Bullett_quad, BP:1994, bulllpen_limit, dinhsibony_og, londhe_recurrence, londhe_ergodicity, MM:25} and the references therein.\\

In this paper, we propose a study of open dynamics for a holomorphic correspondence $F$ on a compact complex manifold $X$, in the presence of a hole. This study presents several challenges arising from some intrinsic differences between the dynamics of correspondences and that of transformations. The foremost challenge is to understand how escape through a hole under the dynamics of a holomorphic correspondence differs from escape under the dynamics of a transformation. Towards that end, one needs to carefully look at orbits of points under respective dynamics. \\

For a transformation $T : X \to X$, every point $x \in X$ has a unique image denoted by $T(x) \in X$, and as a result, a unique forward orbit $\mathcal{O}^{+}(x) := \{ T^{i}(x) : i \ge 0 \}$ starting at $x$. An orbit describes the path a point takes while traveling in space under the dynamics of $T$. Here a point is said to survive until time $n$, if its orbit survives or does not intersect the hole until time $n$. In contrast, trajectory of a point under the dynamics of a correspondence $F$ cannot, in general, be described by a unique orbit, since a point can have multiple images. Consequently, in order to define what it means to say that a point survives, one needs to take into account all the ``orbit branches" starting at that point. At any given finite time $n$, there are only finitely many orbit branches starting at a given point. This motivates us to propose a general definition of a point surviving at a given finite time for correspondences as follows. Let $H \subset X$ denote a hole. A point $z \in X$ is said to survive (or not escape through the hole) until time $n$, if all the orbit branches starting at $z$ do not intersect the hole until time $n$. In other words, $z \in X$ is said to escape, if there exist $n \ge 0$ and at least one orbit branch starting at that point which intersects $H$ at time $n$. A formal definition is stated in Section \ref{sec:general_theory}. In this paper, the escape dynamics for a correspondence is developed using this notion of surviving points. \\
% This is a natural generalisation of the notion of a point escaping the hole from the case of maps. 

Another challenge we encounter while dealing with questions in open dynamics is about the choice of a hole. For an ergodic transformation $T$, any hole of measure $0$ (or $1$) is a trivial hole, in the sense that the survival probabilities $p_n$ at all times $n \ge 0$ are always $1$ (resp. $0$). Consequently, escape rate of a hole of measure $0$ (resp. $1$) is defined to be $0$ (resp. $\infty$). The infinite value of the escape rate reflects the fact that, in just finite time, almost all points escape through the hole. Further, for a hole of positive measure ($\neq 1$), the sequence of survival probabilities are known to decay to $0$. In this paper, we observe that the escape dynamics of an ergodic holomorphic correspondence $F$ for a certain choice of hole exhibits certain features similar to those of an ergodic transformation, while also displaying some fundamental differences. Firstly, for an ergodic correspondence $F$, we see in Section \ref{sec:general_theory} that the sequence of survival probabilities corresponding to a hole of positive measure ($\neq 1$) decays to $0$ - mirroring the case of ergodic transformations. Further, we show in Section \ref{sec:degree2} that holes of measure $0$ located in certain regions of $X$ can constitute a non-trivial choice, in the sense that some holes of measure zero can have a non-zero (finite or infinite) value of escape rate.   \\

This paper is organised as follows. In Section \ref{sec:general_theory}, we develop fundamental notions of survivor sets and survival probabilities for a holomorphic correspondence $F$ equipped with a probability measure $\mu$, with respect to a hole $H$ in $ X$. If $F$ is ergodic, we observe in Proposition \ref{prop:erg_msre} that for any hole of positive measure, the sequence of survival probabilities decays to $0$. We then define the escape rate for a given hole and also discuss some simple yet useful properties escape rate in Theorem \ref{thm:prop_erate}. \\

Section \ref{sec:degree2} investigates open dynamics for the holomorphic correspondence induced by a specific finitely generated rational semi-group of degree $d \ge 2$, which is ergodic with respect to the Dinh-Sibony measure supported on the Julia set of the semigroup. This is in fact one of the most studied examples of a holomorphic correspondence in literature. Most of this section thoroughly discusses the rational semigroup $(\langle z^2, z^2/2\rangle)$, corresponding to the case $d=2$, which allows for simpler computations. In this setting, we study escape rates for various classes of holes, particularly, annular, disk and wedge-shaped regions. The geometric structure and location of these holes together with the dynamics give rise to interesting escape phenomena.  \\

An important result of Section \ref{sec:degree2}, Theorem \ref{thm:finite_escape} states, that any hole of positive measure ($\neq 1$) contained in the Julia set, bounded away from at least one of the boundaries of the Julia set always has escape rate at most $\log 2$. Here the assumption on the hole to be bounded away from at least one of the boundaries is necessary, as we also construct a hole of positive measure ($\neq 1$) contained in the Julia set and containing both the boundaries which exhibits infinite escape rate. Lemma \ref{lem:holeinJulia} describes certain classes of holes in $\widehat{\C}$, which have escape rate exactly $\log 2$. This Lemma also illustrates that holes of different measures can have the same escape rate. Furthermore, Theorem \ref{thm:holes_in_Jc} primarily deals with holes of measure zero, owing to their location in the complement of the Julia set, demonstrating (non-zero) finite as well as infinite values for escape rates. One of the underlying cause of this non-trivial phenomenon is that, under backward iterations of the correspondence, the pre-images of the hole eventually intersect the Julia set. Another reason being, the Dinh-Sibony measure of the pre-image of any measurable set under $F$ is at least as large as the measure of the set itself. We further have two important results, Corollaries \ref{cor:disks_and_complements} and \ref{cor:annular_sectors}, which discuss escape rates of any open disks, complements of any closed disks and annular sectors in $\widehat{\C}$.\\

% unlike an invariant measure for a transformation, the Dinh-Sibony measure satisfies a measure inequality under backward iteration, rather than an invariance relation. That is, the measure of the preimage under $F$ of any measurable set is at least as large as the measure of the set itself. \\

When we look at infinite wedge-shaped regions as holes, we find a remarkable connection between their escape dynamics and the dynamics of the doubling map on the unit interval, see Theorem \ref{thm:relating_erates_2_systems}. We show that the corresponding escape rates coincide, allowing us to derive explicit formulae for certain classes of wedge-shaped holes. Finally, we indicate how these results and techniques can be extended to holomorphic correspondences associated with certain rational semigroups of arbitrary degree \(d\geq 2\) in Theorem \ref{thm:deg_d}. Section \ref{sec:conclusion} concludes with insights into some of the possible future directions arising from this study.   \\

%---------------------------------------

\section{Open Dynamics for holomorphic correspondences}\label{sec:general_theory}

This section is focused on setting up general theoretical framework for open dynamics of holomorphic correspondences by developing an appropriate notion of surviving for a given hole. Firstly we recall the basics on holomorphic correspondences that are required for our work.\\

Let $X$ be a compact complex manifold of dimension $k$. A \emph{holomorphic $k$-chain} is a formal linear combination of the form $\Gamma= \displaystyle \sideset{}{'} \sum \limits_{1 \leq i \leq N} \Gamma_i$, where $\Gamma_i$'s are irreducible and not necessarily distinct complex subvarieties of $X \times X$ of dimension $k$. We call $\Gamma$ a \emph{holomorphic correspondence on $X$} if $\pi_1|_{\Gamma_i}$ and $\pi_2|_{\Gamma_i}$ are proper, surjective and finite-to-one maps for each $1 \leq i \leq N$, where $\pi_1$ and $\pi_2$ denote the projection onto the first and second coordinates respectively.

\noindent For a subset $A \subseteq X$, one can define the following set-valued maps associated to a holomorphic correspondence $\Gamma$ : $F(A):= \pi_2 (\pi_1^{-1} (A) \cap |\Gamma|) {\rm{\ and \ }} F^{\dagger}(A):= \pi_1 (\pi_2^{-1} (A) \cap |\Gamma|)$, where $\displaystyle |\Gamma|:= \bigcup_{i=1}^{N} \Gamma_i$. The sets $F_{\Gamma}(A)$ and $F_{\Gamma}^{\dagger}(A)$ are the `image set' and `pre-image set' of $A$ respectively, under the dynamics of $\Gamma$. Let $z_0 \in \widehat{\C}$ be a generic point. Then, the cardinalities of $F (z_{0})$ and $F^{\dagger} (z_0)$ are  respectively called the \emph{forward degree} (denoted by $d_{f}$) and \emph{topological degree} (denoted by $d_{t}$) of $\Gamma$. We shall use the notations $F$ and $\Gamma$ interchangeably to denote the holomorphic correspondence under consideration. For $n \ge 2$, the sets $F^{n} (A)$ and $(F^{\dagger})^{n} (A)$ are recursively defined. In \cite{londhe_ergodicity}, Londhe showed that for a Borel set $B \subset X$ and for any $n \in \mathbb{N}$, the sets $F^n(A)$ and $(F^{\dagger})^{n} (A)$ are Borel as well.\\ 

Denote by $\mathcal{M} (X)$, the set of all the Borel probability measures supported on $X$. Let $\mu \in \mathcal{M} (X)$ be an \emph{$F^*$-invariant measure}, that is, it satisfies $F^*\mu = d_{t} \cdot \mu$, where $F^*\mu$ denotes the pull-back of the measure $\mu$ with respect $F$. A Borel subset $A$ of $X$ is said to be \emph{almost invariant} with respect to $(F, \mu)$, if there exists a Borel set $A' \subseteq A$ such that $F^{\dagger}(A') \subseteq A$ and $\mu(A')=\mu(A)$. The holomorphic correspondence $F$ is said to be \emph{ergodic} with respect to $\mu$ if for any Borel set $A$ that is almost invariant with respect to $(F, \mu)$, we have either $\mu(A) = 0$ or $\mu(A) = 1$.\\

For a holomorphic correspondence $F$ on a compact Kahler manifold $X$ of dimension $k$, Dinh and Sibony proved in \cite{dinhsibony_og} that if the topological degree $d_{t}$ is greater than the dynamical degree $d_{k-1}$, there exists a pluripolar set $\mathcal{E} \subsetneq X$ such that $\dfrac{1}{d_{t}^{n}} \left( F^{n} \right)^{*} \delta_{z} \to \mu_{F} $ in the weak* topology for all $z \in X \setminus \mathcal{E}$, where $\delta_{z}$ is the point mass at $z$. The limiting measure $\mu_F$ is referred to as the \emph{Dinh–Sibony measure} of $F$. This measure is one of the prototype measure associated to a holomorphic correspondence and the author in \cite{londhe_ergodicity} showed that the correspondence $F$ is ergodic with respect to this measure. \\

% \textcolor{blue}{There is an inconsistency in the usage of the variables x,y,z and w from hereon. I think we should stick to using x,y for map cases (if we are writing stories on map case) and z,w for HC.}

\subsection{Introducing a hole in $X$}
\label{subsec:hole}
Let $H \subset X$ be measurable and we refer to it as a \emph{hole}. The central theme of open dynamics is to ignore a point once its orbit intersects the hole. In case of dynamics of holomorphic correspondence, every point has multiple images, and hence one needs to be careful dealing with all the orbits starting at a point. Towards that end, let us first define the {\it hitting time of a point to a given set}.
\begin{definition}[Hitting time]
    For a given set $A \subset X$, define the hitting time $h_A: X \to \N \cup \{ 0\}$ to the set $A$ by, 
    \[
    h_A(z):= \inf \{ i \ge 0 \ : \ F^{i}(z) \cap A \neq \emptyset \},
    \]
    with the convention, $h_A(z):= \infty$, if $F^{i}(z) \subseteq A^{c}$ for all $ i \ge 0$, where $A^c$ denotes the complement of the set $A$ in $X$.
\end{definition}
 Throughout this paper, whenever there is no ambiguity regarding the set under consideration, we denote the hitting time to the hole $H$ simply by $h$ (without any subscript). For a given hole $H$ and time $n \ge 0$, we say that a point $z \in X$ {\it survives (or does not escape through $H$) until time $n$}, if all the orbits starting at $z$ do not meet $H$ until time $n$. The set of all those points that survive till time $n$ is called as the survivor set at time $n$. A formal definition is presented below.
\begin{definition}[Survivor set at time $n$]
\label{defn:survset}
    Let $H \subset X$ be a hole and $n \in \N \cup \{ 0\}$. The survivor set at time $n$ for $H$ denoted by $\CW_{n} (H)$, is defined as,
    \[
    \CW_{n} (H):= \{ z \in X \ : \ h_{H}(z) > n\}.
    \]
    In particular, for $n=0$, $\CW_{0}(H) = H^{c}$.
\end{definition}

% Before proceeding further we now prove a simple but important lemma about the sets $\CW_{n} (H)$, which will further be used in defining the escape rate through the hole $H$.

Following lemma gives equivalent descriptions of survivor sets and establishes that the sequence of survivor sets is non-increasing.

\begin{lemma}
\label{lem:W_n_formulae}
    Let $H \subset X$ be a given hole. The survivor set at time $n$ has the form,
        \begin{eqnarray}
        \label{eqn:W_n}
            \CW_{n}(H) &= & X \setminus \bigcup \limits_{i = 0}^{n} (F^i)^{\dagger} (H) \nonumber \\
            & = & \{z \in H^c : F (z) \subset \CW_{n - 1} \}  \label{eq:expressions_W_n} \\
            & = & \{z \in \CW_{n - 1} : F (z) \subset \CW_{n - 1} \}. \nonumber
        \end{eqnarray}
        Consequently, $\{ \CW_n (H)\}_{n \ge 0}$ forms a non-increasing nested sequence of measurable sets.
\end{lemma}

\begin{proof}
    By definition of $h$, the hitting time to the hole $H$, we have,
        \begin{equation}\label{eqn:W_n^1}
            \CW_{n}(H) =  \{ z \in X \ : \  F^{i}(z) \cap H = \emptyset, \ \forall \ 0 \le i \le n \}
        \end{equation}
    Using standard set-theoretic arguments, one can prove that all the expressions for $\CW_n$ in Equation \eqref{eq:expressions_W_n} are equivalent. \\
    Consequently, the first expression for $\CW_n$ given in Equation \eqref{eq:expressions_W_n} above guarantees that $\CW_n$ is measurable for all $n \ge 0$. Moreover for all $n \ge 0,$ it is trivial to see that $\CW_n(H) \supseteq \CW_{n+1}(H)$.

\end{proof}

For any two holes in $X$, the following property states how the survivor sets for the union of two holes relate to survivor sets of individual holes. The property holds by simple application of definition of survivor sets and thus we omit the proof.

\begin{property}\label{prop:Wn_union}
    For any  $n \in \mathbb{N}$, $\CW_{n}(H_{1} \cup H_{2}) = \CW_{n}(H_{1}) \cap \CW_{n}(H_{2})$.
\end{property}

\begin{definition}[Survivor set at $\infty$]
    We define {\it survivor set at $\infty$}, denoted by $\CW(H)$, as 
    \[
    \CW(H) := \lim\limits_{n \to \infty} \CW_{n}(H) = \bigcap\limits_{n=1}^{\infty} \CW_{n}(H).
    \]
\end{definition}
When it's clear from the context, we denote the survivor sets at time $n$ and $\infty$ simply by $\CW_n$ and $\CW$ respectively. Survivor set at $\infty$ is the set of points which never escape into the hole. Given a probability measure $\mu$ on $X$, the {\it survival probability at time $n$} is defined to be $\mu(\CW_n)$. The sequence $\{\mu(\CW_n)\}_{n \ge 0}$ measures the rate at which mass escapes through $H$. 
\vspace{3mm}
\begin{proposition}
\label{prop:erg_msre}
Let $F$ be a holomorphic correspondence on $X$ and let $\mu$ be ergodic with respect to $F$. Given a hole $H \subset X$ with $\mu(H) >0$, we have $\mu(\CW_{n}(H)) \to 0$ as $n \to \infty$. 
\end{proposition} 

\begin{proof}
    Let $S_n := \bigcup \limits_{i = 0}^{n} (F^i)^{\dagger} (H)$, which by definition satisfies the sequence of inclusions $S_n \subset S_{n+1}$. So, $\mu (S_n) \rightarrow \mu(\bigcup \limits_{n \ge 0} S_n)$. Also, $\bigcup \limits_{n \ge 0} S_n = \bigcup \limits_{i \ge 0} (F^i)^{\dagger} (H)$. Using Theorem 5.4 of \cite{MS2026}, we have $\mu \left(\bigcup \limits_{i \ge 0} (F^i)^{\dagger} (H) \right) = 1$. Thus, using Equation \ref{eqn:W_n} we have, 
    \[
    \mu \left(\CW_{n}(H) \right) = \mu \left(X \setminus \bigcup \limits_{i = 0}^{n} (F^i)^{\dagger} (H) \right) = \mu(X) - \mu \left(\bigcup \limits_{i = 0}^{n} (F^i)^{\dagger} (H) \right) \to \mu(X) - \mu \left(\bigcup \limits_{n \ge 0} S_n \right) =  0.
    \]
\end{proof}    
% Proposition \ref{prop:erg_msre} above addresses the convergence of $\{\mu(\CW_{n}(H))\}_{n \in \mathbb{N}}$ for ergodic measures $\mu$ with $\mu(H)>0$. 
Proposition \ref{prop:erg_msre} above addresses the convergence of survival probabilities $\{\mu(\CW_{n}(H))\}_{n \in \mathbb{N}}$ when a hole is of positive measure. In case of measure $0$ holes however, we observe two possible cases which are detailed in Subsection \ref{subsec:measure0Holes}. First, the ergodicity of $\mu$ with respect to $F$ does not guarantee that the sequence of survival probabilities converges to $0$ for general holes. In Example \ref{exam:circle} we discuss a measure zero hole $H$ which has survivor sets of full measure at any given time due to the fact $\mu((F^i)^{\dagger}(H))= 0$ for all $i \in \mathbb{N}$, hence exhibiting no decay in survival probabilities. This situation is analogous to the measure $0$ holes in case of ergodic transformations. At the same time, we find in Theorem, \ref{thm:holes_in_Jc}, measure $0$ holes (by virtue of their location), can have survival probabilities strictly less than one, and converging to $0$. Thus, throughout this discussion, we remain open to the possibility of considering measure $0$ holes as well.   \\

One central question posed in the open dynamics of different systems is regarding the rate at which the sequence $\{\mu(\CW_{n}(H))\}_{n \in \mathbb{N}}$ converges to zero. The rate of decay of $\{\mu(\CW_{n}(H))\}_{n \in \mathbb{N}}$ is termed as the \emph{rate of escape}. In chaotic systems like uniformly hyperbolic maps, it was observed that the rate of decay is exponential. In the context of holomorphic correspondences, we define the escape rate as follows.
\begin{definition}[Exponential rate of escape]
\label{defn:escape}
    The exponential rate of escape into a hole $H$ with respect to a measure $\mu$, denoted by $\rho_{\mu}(H)$, is defined to be the following limit, when it exists,
    \[
\rho_{\mu}(H):= \lim\limits_{n \to \infty} -  \ln \mu(\CW_{n}(H))^{1/n} = \lim\limits_{n \to \infty} -  \frac{1}{n}\ln \mu(\CW_{n}(H)).
\]   
\end{definition}

When the above limit exists, points (that is, all the orbits starting at that point) escape through $H$ at an exponential rate. \\

Following theorem mentions some simple yet useful properties of the escape rate. Throughout this paper, we work with holes $H$ that satisfy $\mu(\CW_n(H)) \to 0$.

\begin{theorem}
\label{thm:prop_erate} 
Let $F$ be a holomorphic correspondence defined on $X$ and $\mu$ be an $F^*$ invariant measure. Suppose $H, H_1, H_2$ are holes in $X$. Then we have the following properties.
\begin{enumerate}
    \item If $H_1 \subseteq H_2$, then $\rho(H_1) \le \rho(H_2)$. Consequently, $\rho(H) \leq \rho(\bigcup_{i=0}^{m}(F^{i})^{\dagger}(H))$, where $m \in \mathbb{N}$.
    \item $\rho(H) \leq \rho(F^{\dagger} (H))$.
\end{enumerate}
\end{theorem}
\begin{proof}
    \begin{enumerate}
        \item Let $H_1 \subseteq H_2$, then $\CW_{0}(H_1) = H_1^c \supseteq H_2^c = \CW_0(H_2)$. Assume $\CW_{i}(H_1) \supseteq \CW_i(H_2)$  holds for all $n \ge i \ge 0$. Consider the expression for $\CW_{n+1}(H_{k})$, for $k \in \{1,2\}$ as given in the second expression in Equation \ref{eq:expressions_W_n}. So, we have $\CW_{n+1}(H_{k}) = \{z \in H_{k}^{c}: F(z) \subset \CW_{n}(H_{k})\}$ for $k \in \{1,2\}$. \\
        
        \noindent Making use of $H_{1}^{c} \supseteq H_{2}^{c}$ and our assumption from the $n$-th step of induction that $\CW_{n}(H_{2}) \subseteq \CW_{n}(H_{1})$, we have $\CW_{n+1}(H_{2}) \subseteq \CW_{n+1}(H_{1})$. Hence, $\CW_{n}(H_1) \supseteq \CW_n(H_2)$ for all $n \ge 0$. Subsequently, we have, $\lim\limits_{n \to \infty} -\dfrac{1}{n} \log (\mu(\CW_n(H_1))) \le \lim\limits_{n \to \infty} -\dfrac{1}{n} \log (\mu(\CW_n(H_2)))$. Since, $H \subseteq \bigcup_{i=0}^{m}(F^{i})^{\dagger}(H)$, the second part also follows. \\
        
        \item First we show that $\CW_{n+1}(H) \subseteq \CW_{n}(F^{\dagger}(H))$, for any $n \geq 1$. Let $z \in \CW_{n+1}(H)$. Then from Equation \eqref{eqn:W_n^1} we have $F^{i}(z) \cap H = \emptyset$, for $0 \leq i \leq n$, which is same as $z \in H^{c} \, \, \text{and} \, \, F^{i}(z) \cap H = \emptyset, \, \text{for} \, \, 1 \leq i \leq n$. The second condition boils down to $F(w) \cap H = \emptyset, \, \forall w \in F^{i}(z), \forall 0 \leq i \leq n$. \\
        
        \noindent This implies that there doesn't exist $w \in F^{i}(z)$ satisfying  $w \in F^{\dagger}(H),  \, \text{for} \, \, 0 \leq i \leq n$. Equivalently, $F^{i}(z) \cap F^{\dagger}(H) = \emptyset$. Using $z \in H^{c}$ and the above condition we will have $z \in \CW_{n}(F^{\dagger}(H)) \setminus H$. Hence, $\CW_{n+1}(H) \subseteq \CW_{n}(F^{\dagger}(H)) \setminus H \subseteq \CW_{n}(F^{\dagger}(H))$. Consequently, $\displaystyle \frac{-\mathrm{ln}(\mu(\CW_{n+1}(H)))}{n+1} \geq \frac{-\mathrm{ln}(\mu(\CW_{n}(F^{\dagger}(H))))}{n}$, which implies $\rho(H) \leq \rho(F^{\dagger} (H))$. 
\end{enumerate}
\end{proof}

\section{Open dynamics for a rational semigroup}
\label{sec:degree2}

We now focus on one of the most studied example of dynamics of holomorphic correspondences induced by a finitely generated rational semigroup, 
\[
G_{(d,a)} = \left \langle z^d, \dfrac{z^d}{a}, \dfrac{z^d}{a^2}, \cdots, \dfrac{z^d}{a^{d - 1}} \right \rangle,
\] 
where $a \in \mathbb{C}$ is such that $|a| > 1$ and $d \ge 2$. This is a generalisation of [\cite{hink_martin}, Example 1] to a higher degree $d \ge 2$. The holomorphic correspondence $F$ associated with $G_{(d,a)}$ assigns $d$-many images to any point $z \in \C$, that is, $ F(z) = \left\{ z^d, \dfrac{z^d}{a}, \dfrac{z^d}{a^2}, \cdots, \dfrac{z^d}{a^{d - 1}} \right\} $. The variety representation of $F$ is given by $\sum \limits_{j \, = \, 1}^{d} \Gamma_{j}$, where $\Gamma_{j}$ denotes the graph in $\widehat{\C} \times \widehat{\C}$ of the polynomial $\dfrac{z^d}{a^{j - 1}}$. We start with computing its Julia set and the associated limiting measure from Boyd's equidistribution result, which was well studied in \cite{boyd_measure}. Since detailed proofs of these results for $d \ge 3$ are not available in the existing literature, we provide them here for completeness.

\begin{theorem}\label{thm:Julia_degree_n}
    Let $d \ge 2$. The Julia set $J_{G_{(d,a)}}$ of the semigroup $G_{(d,a)}$ is $\{z \in \C: 1 \le |z| \le |a| \}$. 
\end{theorem}
\begin{proof}
    Firstly, note that the semigroup $G_{(d,a)} = \left\{\dfrac{z^{d^k}}{a^q} : 0 \le q < d^k, k \in \N \right\}$. Also, using Corollary 3.1 in \cite{hink_martin}, we have, $J_{G_{(d,a)}} = \overline{\bigcup \limits_{g \, \in \, G_{(d,a)}} J(g)}$, where $J(g)$ denotes the Julia set of the rational map $g$. It can be seen that, for $k, q \in \N$, we have $J \left(\dfrac{z^{d^k}}{a^q}\right) = \left \{ z \in \C : |z| = |a|^{\dfrac{q}{d^k - 1}} \right\}$. Since the set $\left\{ \dfrac{q}{d^k - 1} : 0 \le q \le d^k - 1 \right\}$ is dense in $[0,1]$, it follows that,
    \[
    J_{G_{(d,a)}} =  \overline{\bigcup_{\substack{k \, \in \, \N, \\ 0 \, \le q \, \le \, d^k - 1}} J \left(\dfrac{z^{d^k}}{a^q}\right)} = \{z \in \C: 1 \le |z| \le |a| \}
    \]
\end{proof}
For any rational semigroup $S$, we denote by $\mu_S$ the measure which is obtained as the limit (which we refer to as the Boyd measure) of the sequence of measures that appears in the equidistribution result of Boyd, as introduced in \cite{boyd_measure}. It was also shown in that paper that the support of $\mu_S$ is the Julia set $J_S$ of the semigroup $S$. We now explicitly find $\mu_{G_{(d,a)}}$ for the semigroup of interest. 
\begin{theorem}
    Let $d \ge 2$ and consider the rational semigroup $G_{(d,a)}$. Then, for any Borel set $A \subset J_{G_{(d,a)}}$ we have,
    \begin{equation}\label{eq:Dinh-Sibony_deg_d}
        \mu_{G_{(d,a)}} (A) = \dfrac{m (\log A)}{2 \pi \log |a|},
    \end{equation}
    where $m$ denotes the Lebesgue measure on $\C$ and $\log A$ denotes the image of the set $A$ under the $z \mapsto \text{Log } z$ map from $J_{G_{(d,a)}}$ to $\C$, where $\text{Log}$ denotes the principal branch of the log function. 
\end{theorem}
\begin{proof}
    To begin with, observe that $\log (J_{G_{(d,a)}}) = \{z \in \C: 0 \le {\rm Re} (z) \le \log |a|, \ 0 \le {\rm Im} (z) < 2 \pi \}$ which is a rectangle in $\C$. We construct a sequence of measures by appropriately approximating the whole rectangle by using some specific points, which we describe below. Let $k \in \N \cup \{0\}$ and let $r, s = 1, 2, 3, \cdots, d^k$.
    \[
    z_{(r,s)}^{k} = \dfrac{2r - 1}{2 d^k} \log |a| + i \, \dfrac{(2s - 1) \pi}{d^k}.
    \]
    Let $\mu_k = \dfrac{1}{d^{2k}} \sum \limits_{r \, = \, 1}^{d^k} \sum \limits_{s \, = \, 1}^{n^k} \delta_{z_{(r,s)}^{k}}$, where $\delta_{z}$ denotes the Dirac delta measure supported on $\{z\} $. Observe that, as $k \to \infty$, the set of points $z_{(r,s)}^{k}$ forms a dense subset of the whole rectangle $\log (J_{G_{(d,a)}})$. Thus, we have the limit measure to be supported on this set. After performing the required normalisation using the area of the rectangle  $\log (J_{G_{(d,a)}})$, we end up with the limit of $\mu_k$ to be $\mu_{G_{(d,a)}} (A) = \dfrac{m (\log A)}{2 \pi \log |a|}$, for any Borel set $A \subset J_{G_{(d,a)}}$.
\end{proof}

From hereon, in this section we study a particular case of the above defined semi-group with $d = a = 2$. For notational simplicity, we shall denote the holomorphic correspondence induced by $G_{(2,2)}$ by $F$, the Julia set $J_{G_{(2,2})}$ by $J$, $\mu_{G_{(2,2)}}$ by $\mu$, and escape rate $\rho_{\mu}$ by $\rho$. Our main attention will be on particular holes of annular, disk and wedge-shaped.

\subsection{Escape rates for disks and annuli of positive measure}
In this subsection we consider holes of annular regions or disks located in various positions in $\widehat{\C}$ and investigate how the sequence of survival probabilities behave.

\begin{lemma}
\label{lem:holeinJulia}
    Let $(F,\mu)$ be the ergodic holomorphic correspondence induced by the rational semigroup $G_{(2,2)}$ on $\widehat{\C}$ and let $q \ge 2$. Consider a hole of one of the following type.
    \begin{enumerate}
        \item $H = \left\{ |z| < 2^{i/2^q} \right\}$ for $0 \le i \le 2^q-1$.
        \item $H = \left\{ |z| > 2^{j/2^q} \right\}$ for $1 \le j \le 2^q$. 
        \item $H = \left\{2^{i/2^q} < |z| < 2^{j/2^q} \right\}$ for $1 \le i < j \le 2^q-1$ with $i$ and $j $ satisfying
    \begin{equation}
    \label{eq:Condition_i_j}
        2i < j \ \ \text{and} \ \ 2^q+i < 2j.
    \end{equation}
    \end{enumerate}
    Then $\rho(H) = \log 2$.
\end{lemma}
\begin{proof}
    \begin{enumerate}
        \item First, let $H = \left\{ |z| < 2^{i/2^q} \right\}$ for $0 \le i \le 2^q-1$. Note that $\CW_0 = H^c = \left\{ |z| \ge  2^{i/2^q} \right\}$. We establish by induction that 
        \begin{equation} 
        \label{eqn:w_n_induction}
            \CW_n= \left\{ |z| \ge 2^{\frac{i+2^q+\cdots+2^{q+n-1}}{2^{q+n}}} \right\} \ \  \text{for} \ \ n \ge 1 .
        \end{equation} 
        A simple calculation shows that for $n = 1$,
        \[ 
        \CW_1= \left\{ z \in \ \CW_0 \ | \ F(z) \subset \CW_0 \right\} = \CW_0 \cap \left\{ |z| \ge 2^\frac{i}{2^{q+1}} \right\} \cap \left\{ |z| \ge 2^{\frac{i+2^{q}}{2^{q+1}}} \right\} = \left\{ |z| \ge 2^{\frac{i+2^{q}}{2^{q+1}}} \right\}.
        \]
        Now, assuming that the expression in Equation \eqref{eqn:w_n_induction} holds for $n = k$, we prove that it holds for $n = k+1$ as well. Observe that,
        \[
        \CW_{k+1}= \CW_k \cap \left\{ |z| \ge 2^{\frac{i+2^q+\cdots+2^{q+k-1}}{2^{q+k+1}}} \right\} \cap \left\{ |z| \ge 2^{\frac{i+2^q+\cdots+2^{q+k}}{2^{q+k+1}}} \right\} = \left\{ |z| \ge 2^{\frac{i+2^q+\cdots+2^{q+k}}{2^{q+k+1}}} \right\}.
        \]
        Then, for every $n \ge 1$, $\mu(\CW_n) = \frac{2 \pi}{2\pi\, \log 2} \left( \log 2 - \frac{i+2^q+\cdots+2^{q+n-1}}{2^{q+n}} \log 2\right) = \frac{2^{q} -i}{2^{q+n}}$.
        And hence,
        \[
        \rho(H)=\lim\limits_{n \to \infty}-\frac{1}{n} \log \mu(\CW_n) = \log 2.
        \]\\
        \item This case can be proved analogous to the previous case.\\
        \item Let $H = \{2^{i/2^q} < |z| < 2^{j/2^q} \}$ for $1 \le i < j \le 2^q-1$ with $2i < j$ and $2^q+i < 2j$. Let us denote $\CW_{01}:=\{ |z| \le 2^{i/2^q} \}$ and $\CW_{02}:= \{ |z| \ge  2^{j/2^q} \}$. Note, $\CW_0 = H^c = \CW_{01} \cup \CW_{02}$ and $\CW_1 = \CW_0  \cap \{z \in X \ | \ F(z) \subset \CW_0 \}$. \\
        
        \noindent Observe that since $\left|\frac{z^2}{2}\right| \le |z^2|$, we have $F(z)\subset \CW_{0}$ iff $F(z)\subset \CW_{01}$ or $F(z)\subset \CW_{02}$, or $\frac{z^2}{2} \in \CW_{01}$ and $z^2 \in \CW_{02}$. Under the conditions $2i < j$ and $2^q+i<2j$, we have $\left\{ z \in X \ | \ \frac{z^2}{2} \in \CW_{01}, \ z^2 \in \CW_{02} \right\} \subset H$, hence, $\CW_0  \cap \left\{ z \in X \ | \ \frac{z^2}{2} \in \CW_{01}, \ z^2 \in \CW_{02} \right\} = \emptyset$.\\
        
        \noindent Next, observe that $\left\{z \in \CW_{01} \ | \ F(z) \subset \CW_{01} \right\} = \left\{|z| \le 2^{i/2^{q+1}} \right\}$ and $\{z \in \CW_{02} \ | \ F(z) \subset \CW_{02} \} = \left\{|z| \ge 2^{\frac{j+2^q}{2^{q+1}}} \right\}$. Moreover, simple calculations yield, $\left\{z \in \CW_{01} \ | \ F(z) \subset \CW_{02} \right\} = \emptyset = \{z \in \CW_{02} \ | \ F(z) \subset \CW_{01} \}$. Therefore, $\CW_1= \left\{|z| \le 2^{\frac{i}{2^{q+1}}} \right\} \cup \left\{|z| \ge 2^{\frac{j+2^q}{2^{q+1}}} \right\}.$ \\
        
        \noindent Next, one can prove using induction that $\CW_n= \left\{|z| \le 2^{\frac{i}{2^{q+n}}} \right\} \cup \left\{|z| \ge 2^{\frac{j+2^q+\cdots + 2^{q+n-1}}{2^{q+n}}} \right\} \ \ \ \text{for all} \ \ n \ge 1.$ Then, $\mu(\CW_n) = \frac{2^q+i-j}{2^{q+n}}$. Hence, $\rho(H)=\lim\limits_{n \to \infty}-\frac{1}{n}\log \mu(\CW_n) = \log 2$.
    \end{enumerate}
\end{proof}

Using the above lemma we now study escape rates of more general holes. On that note, we present an important result which holds for holes of any shape and size lying away from at least one of the boundaries of the Julia set.
\begin{theorem}\label{thm:finite_escape}
For an ergodic holomorphic correspondence $(F,\mu)$ induced by the rational semigroup $G_{(2,2)}$ on $\widehat{\C}$, the escape rate of the Julia set, $\rho(J) = \infty$. Moreover, any $H \subsetneq J$ which is bounded away from at least one of the boundaries of the Julia set with $\mu(H)>0$, has $\rho(H) \le \log 2$.
\end{theorem}
\begin{proof}
    \begin{enumerate}
        \item If $H=J$ then $\CW_0= J^c$ and $\CW_{n} \subset J^c$ for all $n \ge 1$. This implies $\mu(\CW_n) = 0$ for all $n \ge 0$ and hence $\rho(J) = \infty$. \\

        \item For $ H \subset J$ which is bounded away from both the boundaries of the Julia set, there exists $q > 2$ large enough such that $H \subset \left\{2^{1/2^q} < |z| < 2^{ \frac{2^q-1}{2^q}} \right\}$. Note that the conditions \eqref{eq:Condition_i_j} holds for $i = 1$ and $j = 2^q-1$. Hence by Lemma \ref{lem:holeinJulia} and Theorem \ref{thm:prop_erate}, $\rho(H) \le \log 2$. Further, if $H$ is bounded away from only one of the boundaries, say (without loss of generality) $|z|=1$, then there exists $q \ge 2$ and $1 \le j \le 2^q$ such that $H \subset \left\{ |z| > 2^{j/2^q} \right\} $ and again by an application of Lemma \ref{lem:holeinJulia} and Theorem \ref{thm:prop_erate}, gives $\rho(H) \le \log 2$.  
    \end{enumerate}
\end{proof}

% \begin{corollary}
%     For holes of the form $H = \{ z \in \widehat{\C} : r_1 < |z| <  r_2, \ Arg(z) \in (\theta_1, \theta_2)\}$ for some $1 \le r_1 < r_2 \le 2$, $0 \leq \theta_1 < \theta_2 < 2\pi$, $\rho(H) \leq 2$.
% \end{corollary}

Following example elucidates why the assumption on the location of holes in $J$ in the above theorem is necessary. We can find non-trivial holes in the Julia set $J$ through which, in finite time almost all the points escape. In other words, the example shows the existence of a hole in $J$ of positive measure which has infinite escape. An interesting observation is that this hole contains both the boundaries of $J$.
\begin{example}
    Consider $H = \left\{ 1 \le |z| < 2^{1/4} \right\} \cup \left\{2^{3/8} < |z| \le 2 \right\}$, then $\CW_0 = \left\{ 2^{1/4} \le |z| \le 2^{3/8} \right\} \cup J^c$, and simple calculation yields $\CW_1 = J^c$. This implies $\mu(\CW_n) = 0, \forall n \geq 1$, and hence, $\rho(H) = \infty$.
\end{example}
\medskip

\subsection{Measure $0$ Holes}\label{subsec:measure0Holes}

% Below we consider various subsets of $J^c$ as holes, and establish that it is possible for non-trivial subsets to exhibit finite or infinite escape rate values. Upon careful observation however, one can notice that if a hole is contained in only one of the two components of $J^c$ then it must have finite escape rate.

% Recall that any zero measure hole in case of a transformation $T$, has zero escape rate, hence is considered a trivial scenario. 
Recall that, in case of a transformation $T$, if a Borel set $A$ has measure zero, the measure-preserving property ensures that $T^{-i}(A)$ are also of measure $0$ for all $i \in \mathbb{N}$. In case of correspondences as well, we can find analogous trivial cases of measure $0$ holes having zero escape rate. Following example demonstrates the same.

% As explained in Subsection \ref{subsec:hole}, we explicitly design holes located away from the support of the Dinh-Sibony, which exhibit non-zero finite escape rate values. 

\begin{example}[Circle]\label{exam:circle}
Let $H = \{  |z| = r\}$ be a circle of radius $r > 0$ centered at $0$ in $\widehat{\C}$. Then $F^{\dagger}(H) = \{ |z| = r^{1/2} \} \cup \{ |z| = (2r)^{1/2} \}$ and similarly, for any $i \ge 0 $, $(F^{i})^{\dagger}(H)$ is a union of at most $2^{i}$ many disjoint concentric circles. This implies, $ \mu((F^i)^{\dagger}H) = 0$ for all $i \ge 0$ and hence $\rho(H) = 0$.

% Consider $H= \{\frac{1}{2} < |z| < 1 \}$ of measure $0$, then $F^{\dagger}(H) = \{ \frac{1}{\sqrt{2} } < |z| < 1  \} \cup \{ 1 < |z| < \sqrt{2} \}$ depicting, $\mu(F^{\dagger}(H)) > 0$.
    
\end{example}

An interesting scenario for correspondences however, is that we can find holes of measure $0$ with non-zero values of escape rate, which can be finite as well as infinite. Heuristically, this behavior is a consequence of the measure-theoretic property $\mu(A) \le \mu(F^{\dagger}(A))$. As a consequence, even if $A$ is a Borel set of measure zero, the measures of its pre-images can become non-zero and grow upon repeated application of $F^{\dagger}$. Example 4.1 in \cite{londhe_ergodicity} demonstrates this. Theorem below looks at holes of measure $0$ which are subsets of $J^c$.

%Characterisation and examples of holes contained in $J^c$ with infinite escape rate
\begin{theorem}\label{thm:holes_in_Jc}
    Let $(F, \mu)$ be an ergodic holomorphic correspondence induced by the rational semigroup $G_{(2,2)}$ on $\widehat{\C}$. Let $l_1, l_2 \ge 0$. Then,
    \begin{enumerate}
    \item $\rho(J^c) = \infty$. Moreover, any hole which contains $J^c$ has escape rate $\infty$.
    \item If $H = \left\{ |z| < 2^{-l_1} \right\}$, or $H = \left\{ |z| > 2^{1+l_2} \right\}$, then $\rho(H) = \log 2$. In particular, each connected component of $J^c$ has escape rate $\log 2$. \label{hole:type}
    \item For fixed $k \in \N$, let the annulus $H = \{ \frac{1}{2^{(2^k-1)}} < |z| < \frac{1}{2^{(2^{k-1}-1)}}\}$ be a hole. Then $\rho(H) = \log 2$.
    \item Any hole of the form $H = \left\{ |z| < 2^{-l_1} \} \cup \{ |z| > 2^{1+l_2} \right\}$ has escape rate $\rho(H) = \infty$.
    \end{enumerate}
\end{theorem}

\begin{proof}
    \begin{enumerate}
        \item For $H = J^c$, $\CW_{0} = J = \{1 \le |z| \le 2 \}$. Note, $F(z) \subset \CW_0$ iff $2^{1/2} \le |z| \le 2$ and $1 \le |z| \le 2^{1/2}$. This implies $\CW_1 = \left\{ |z| = 2^{1/2} \right\}$. Hence $\mu(\CW_1) = 0$ and consequently $\mu(\CW_n) = 0, \forall n \geq 2$. Thus, $\rho(J^c) = \infty$. The second part follows by an application of Theorem \ref{thm:prop_erate}.\\
        \item Let $H = \left\{ |z| < 2^{-l_1}\right\}$ with $l\ge 0$. Then $\CW_0 = \left\{ |z| \ge 2^{-l_1} \right\}$ and one can see using induction that $\CW_n = \left\{ |z| \ge 2^{\frac{-l_1+1+2+\cdots+2^{n-1}}{2^n}} \right\}$ for all $n \ge 1$. For all $n$ large enough such that $l_1 < 1 + 2 + \cdots + 2^{n-1}$, we have $\mu(\CW_n) = \frac{1+l_1}{2^n}$ and hence $\rho(H) = \log 2$. The other case $H= \left\{ |z| > 2^{1+l_2} \right\}$ can be dealt analogously by observing $\CW_n = \left\{ |z| \le 2^{\frac{1+l_2}{2^n}} \right\}$. In particular, if $l_1 = 0$ or $l_2 = 0$ then $H$ is one of the two connected components of $J^c$, and the result holds.\\
        \item  As given in \eqref{hole:type} above, $\rho(\{ |z| < 1\}) = \log 2$, and $H \subset \{ |z| < 1\}$, we have, $\rho(H) \le \log 2$. The reverse inequality can be proved as below.\\
    Let $f(z):= \frac{z^2}{2} :\widehat{\C} \to \widehat{\C}$ be one of the two rational maps generating the semigroup. By definition, for any $i \ge 0$, and any $H \subset X$, $(F^{i})^{\dagger}(H) \supset f^{-i}(H)$. Consider the set, $\CS_{n}(H) := X \setminus \bigcup\limits_{i=0}^{n}f^{-i}(H)$, for $n \ge 0$. Then, $\CW_{n}(H) \subset \CS_{n}(H)$ and hence, 
    \[
    \rho(H) \ge -\lim\limits_{n \to \infty} \frac{1}{n} \log \mu(\CS_{n}(H)),
    \]
    provided the limit on the right side exists. We next prove that the limit in fact exists and is $\log 2$. \\
    An important observation we make here is that, under backward iterations of $f$, the hole $H$ intersects $J$ in precisely $k$ steps, $f^{-k}(H) = \{ 1 \le |z| < 2^{1/2} \}$. Next, note that $\{ f^{-j}(H)\}_{j=0}^{k-1}$ are contiguous annuli in $\{ |z| < 1\}$, with their union given by, $\bigcup\limits_{j=0}^{k-1} f^{-j}(H)= \{  \frac{1}{2^{(2^k-1)}} \le |z| < 1 \}$.\\
    Moreover, for $i \ge 0$, 
    \[
    f^{-i}\left( f^{-k}(H) \right) = \lbrace  2^{\frac{2^{i}-1}{2^{i}}} \le |z| < 2^{\frac{2^{i+1}-1}{2^{i+1}}}\rbrace.
    \]
    Hence $\{ f^{-(i+k)}(H) \}_{i \ge 0}$ are contiguous annuli in $\{ 1 \le |z| \le 2 \}$, and,
    \[
    \bigcup\limits_{i=0}^{n}f^{-(i+k)}(H)= \lbrace 1 \le |z| < 2^{\frac{2^{n+1}-1}{2^{n+1}}} \rbrace.
    \]
    For $n \ge 0$, $\CS_{n+k}(H) = \{ |z| <  \frac{1}{2^{(2^k-1)}}\} \cup \{ |z| \ge 2^{\frac{2^{n+1}-1}{2^{n+1}}} \}$ and since $\mu$ is supported on $\{ 1 \le |z| \le 2 \}$ we have,
    
    \[
    \mu(\CS_{n+k}(H)) = \mu \left( \lbrace2^{\frac{2^{n+1}-1}{2^{n+1}}} \le |z| \le 2 \rbrace \right) = \frac{1}{2^{(n+1)} }.
    \]
    Therefore, the limit in question exists and is given by,
    \[
    -\lim\limits_{n \to 0} \frac{1}{n+k} \mu(\CS_{n+k}(H)) = \log 2,
    \]
    proving the other inquality.\\
        \item Let $l_1, l_2 >0$ and $H= A \cup B$, where we denote $A= \left\{ |z| < 2^{-l_1} \right\}$ and $B= \left\{ |z| > 2^{1+l_2} \right\}$. By Property \eqref{prop:Wn_union} we have $\CW_n(H) = \CW_n(A) \cap \CW_n(B)$. We consider the expressions for $\CW_n(A)$ and $\CW_n(B)$ as obtained in the previous case \eqref{hole:type}. For given $l_1$ and $l_2$, there exists $N \in \N$ such that for all $n \ge N$, $-l_1+1+2+\cdots + 2^{n-1} > 1+l_2$, which implies $\CW_n(A) \cap \CW_n(B) = \emptyset$ for all $n \ge N$. Thus, $\rho(H) = \infty$.
    \end{enumerate} 
\end{proof}

As a direct consequence of Lemma \ref{lem:holeinJulia}, and Theorems \ref{thm:finite_escape} and \ref{thm:holes_in_Jc}, we obtain the following observations on the escape rates associated with general disks, annuli and annular sectors. First corollary below states that any hole that is an open (or closed) disk, or the complement of a disk, has escape rate exactly equal to $\log 2$, provided that its closure does not contain the Julia set. Second corollary below establishes that any annulus or annular sector whose closure does not contain the Julia set has finite escape rate bounded above by $\log 2$.

\begin{corollary}\label{cor:disks_and_complements}
    For any $s < 2$ and $1 < r $, 
    \[
    \rho(\{ |z| < s\}) = \rho(\{ |z| > r\}) = \log 2.
    \]
\end{corollary}

\begin{corollary}\label{cor:annular_sectors}
    Let $H= \{ z \in \C \ : \ r_1 \le |z| \le r_2 \ \text{and} \ Arg(z) \in (\theta_1, \theta_2) \}$ for some $0 \le r_1 \le r_2 < \infty$ and $0 \le \theta_1 \le \theta_2 < 2\pi$ with $J \nsubseteq \overline{H}$ then $\rho(H) \le \log 2$.
\end{corollary}

\medskip

\subsection{Escape rates for wedge-shaped holes}
In this subsection we consider a (finite or infinite) wedge in $\widehat{\C}$ bounded between two rays originating at $0$, as a hole. Limited to the scope of this subsection, we rescale the range of argument parameter from $[0, 2\pi)$ to $[0,1)$. That is, for $z \in \C$ with $z = re^{2 \pi \iota \theta}$, its polar co-ordinates $(r, \theta)$ are given by $r = |z|$ and $Arg(z) := \theta$, with $\theta \in [0,1)$. 

Let us first discuss how an individual ray behaves under the dynamics of $F$. For any $I \subset [0,1)$, let $R_I:= \{ z : Arg(z) \in I \}$. By abuse of notation we denote $R_{\{ \theta\}}$ by $R_{\theta}$. Note that $ F^{\dagger}(R_{\theta}) = R_{\frac{\theta}{2}} \ \cup \ R_{\frac{\theta+1}{2}} = R_{T^{-1}\theta}$, where $T: [0,1) \to [0,1)$ is the doubling map given by $T(x) = 2x \mod 1$. 

Consider the map $\BP : \widehat{\mathbb{C}} \to \R/\Z$ defined by $\BP(r e^{2 \pi \iota \theta}) = \theta$, which is the projection onto the argument parameter. Note that, $ \BP^{-1}(\{\theta\}) = R_{\theta}$ and $\BP^{-1}([\theta, \phi)) = R_{[\theta, \phi)}$. Moreover, we observe that the action of $F$ on a ray $R_{\theta}$ can be described using the doubling map $T$ through the projection $\BP$ in the following sense.
\[
\BP(F(R_{\theta}))= \BP(R_{2\theta \, \text{mod }1}) = T(\theta) = T(\BP(R_{\theta})).
\]

Due to rescaling of the argument parameter to $[0,1)$, the formula for $\mu$ reduces to,
\[
\mu(A) = \frac{m(\log (A \cap J))}{\log 2}, \ \ \text{for any Borel set } \ A \subset \widehat{\C},
\]
where $m$ denotes the Lebesgue measure on $\widehat{\C}$. 
We have an interesting result of how the Dinh-Sibony measure $\mu$ relates with the one dimensional Lebesgue measure $\lambda$ on $\R/\Z$.
\begin{lemma}\label{lem:push_forward_DS}
     The one-dimensional Lebesgue measure $\lambda$ is the pushforward of the Dinh-Sibony measure $\mu$ under projection $\BP$ defined above, that is,
    \begin{equation}\label{eq:push_forward}
        \BP_{*} \mu = \lambda.
    \end{equation}
\end{lemma}

\begin{proof}
    It is enough to prove that Equation \eqref{eq:push_forward} holds for sets in a generating semi-algebra $\mathcal{S}$ for the Lebesgue sigma algebra on $[0,1)$. Recall $\mathcal{S}:= \{[a,b) : 0 \le a,b \le 1\}$ is a generating semi algebra. For $0 \le \theta,\phi \le 1$, $[\theta, \phi) \in \mathcal{S}$ and $\BP^{-1}[\theta, \phi) = R_{[\theta,\phi)}$ is a Borel set.
    \begin{eqnarray*}
    \mu(\BP^{-1}[\theta, \phi)) & =  & \frac{m(\log (R_{[\theta,\phi)} \ \cap \ J))}{\log 2}\\
    & = & \frac{ m(\{z \in \C: 0 \le {\rm Re} (z) \le \log 2, \ \theta \le {\rm Im} (z) < \phi \})}{\log 2}\\
    & = & \frac{(\phi-\theta)\log 2}{\log 2} = \lambda([\theta, \phi)).
\end{eqnarray*}
     This concludes the proof.
\end{proof}
The projection $\BP$ acts on countable unions and complements of wedge-shaped regions as follows.
\begin{align}\label{eq:Defn_P}
\begin{split}
  \BP\left(\bigcup\limits_{i=1}^{\infty} R_{(\theta_i, \phi_i)}\right) & =  \bigcup\limits_{i=1}^{\infty} (\theta_i, \phi_i), \ \ \ 0 \le \theta_i < \phi_i \le 1\ \  \text{for all } i \ge 1, \\ 
    \BP\left(R_{(\theta,\phi)}^c\right) & = (\theta, \phi)^c = \left(\BP(R_{(\theta,\phi}))\right)^c .
\end{split}
\end{align}

Below we recall a well-known formula for escape rate for the doubling map $T$ with respect to the Lebesgue measure, where a dyadic interval is taken as a hole. The result can be found in [\cite{BY}, Lemma 4.3.1]. 
\begin{lemma}\label{lem:Doubling_MarkovHole}
    Let $T: [0,1) \to [0,1)$ be the doubling map and $\rho_{\lambda}(\cdot)$ denote the escape rate for $T$ with respect to the Lebesgue measure $\lambda$. Then, for any fixed $N \ge 2$ and $1 \le i \le 2^N$, $\rho_{\lambda}\left(\left(\frac{i-1}{2^N}, \frac{i}{2^N}\right)\right)$ exists, and is given by
    \[
    \rho_{\lambda}\left(\left(\frac{i-1}{2^N}, \frac{i}{2^N}\right)\right) = - \log \frac{c_{i,N}}{2},
    \]
    where $c_{i,N} < 2$ is a constant depending on the dyadic interval under consideration.
\end{lemma}

The following theorem establishes that the escape rate for the holomorphic correspondence $F$ into an infinite wedge can be simply derived using the doubling map on the unit interval. This result also gives us an insight into the fact that the dynamics of $F$ on such wedge-shaped regions behaves like the dynamics of the doubling map on $[0,1)$.
\begin{theorem}\label{thm:relating_erates_2_systems}
    Let $(F, \mu)$ be the ergodic holomorphic correspondence induced by the rational semigroup $G_{(2,2)}$ on $\widehat{\C}$. Suppose $H = R_{(\theta_1, \theta_2)}$ for $0 \le \theta_1 < \theta_2 \le 1$, is a hole in $\widehat{\C}$. Then the escape rate into $H$ with respect to $\mu$ for the holomorphic correspondence $F$ is well defined, and, is equal to the escape rate into $\BP(H) = (\theta_1, \theta_2)$ with respect to $\lambda$ for the doubling map. That is, 
    \[
    \rho_{\mu}(R_{(\theta_1, \theta_2)}) = \rho_{\lambda}\big((\theta_1, \theta_2)\big).
    \]
    \\
    In particular, if $(\theta_1, \theta_2) = \left(\frac{i-1}{2^N}, \frac{i}{2^N}\right)$ for some $1 \le i \le 2^N$, is a dyadic interval, then,
    \[
    \rho_{\mu}(R_{(\theta_1, \theta_2)}) = - \log \frac{c_{i,N}}{2},
    \]
    where $c_{i,N} < 2$ is the constant given in Lemma \ref{lem:Doubling_MarkovHole}.
\end{theorem}
\begin{proof}
    Let $0 \le \theta_1 < \theta_2 \le 1 $, $H = R_{(\theta_1, \theta_2)}$ and denote by $G := \BP(H) =(\theta_1, \theta_2)$. Note that $F^{\dagger}(H) = R_{T^{-1}((\theta_1, \theta_2))} =R_{\left(\frac{\theta_1}{2} , \frac{\theta_2}{2}\right)} \ \bigcup \ R_{\left(\frac{\theta_1+1}{2} , \frac{\theta_2+1}{2}\right)}$. By definition of $\BP$ we get, $\BP(F^{\dagger}(H)) = T^{-1}(\BP(H))$. Similarly, we can see that for every $i \ge 2$, $(F^{i})^{\dagger}(H) = R_{T^{-i}((\theta_1, \theta_2))}$ is union of $2^{i}$ many disjoint open infinite wedge-shaped regions in $\widehat{\C}$. Hence, by Equation \eqref{eq:Defn_P} we have,
    \[
    \BP\big((F^{i})^{\dagger}(H)\big) = T^{-i}(\BP(H)).
    \]
    Using Equation \eqref{eq:Defn_P} we get,
    \[
    \BP(\CW_n(H)) = \left( \BP\left(\bigcup \limits_{i = 0}^{n} (F^i)^{\dagger} (H) \right) \right)^c = \left( \bigcup \limits_{i = 0}^{n} \BP \left( (F^i)^{\dagger} (H) \right)\right)^c = \left( \bigcup \limits_{i = 0}^{n} T^{-i}(\BP(H)) \right)^c = \CW_{n}^T(G).
    \]
    Similarly since $\mathbf{P}^{-1}((\theta,\phi)) = R_{(\theta, \phi)}$, one can see that, $\CW_n(H) = \BP^{-1}(\CW_{n}^T(G))$. Then using Lemma \ref{lem:push_forward_DS} we get,
    \[
    \rho_{\mu}(H) = -\lim\limits_{n \to \infty} \frac{1}{n} \log \mu(\CW_n(H)) = -\lim\limits_{n \to \infty} \frac{1}{n} \log \lambda(\CW_{n}^T(G)) = \rho_{\lambda}(G).
    \]
    In particular, for $(\theta_1, \theta_2) = \left(\frac{i-1}{2^N}, \frac{i}{2^N}\right) $ with $1 \le i \le 2^N$, Lemma \ref{lem:Doubling_MarkovHole} yields the desired result.
\end{proof}

\medskip

Next, we look at sectors in $\widehat{\C}$ as holes. For any $0 < l < \infty$ and $I \subset[0,1)$, define, $R_{l,\, I} := \{ z = re^{2\pi \iota \theta} : 0 \le r \le l \ \text{ and } \  \theta \in I \}$. Note, $F^{\dagger}(R_{l, \, \theta}) = R_{l^{1/2}, \, T^{-1}\theta} \ \cup \ R_{(2l)^{1/2}, \, T^{-1}\theta} = R_{(2l)^{1/2}, \, T^{-1}\theta} $. \\

Let us first deal with a simpler case when $l=2$, as $\mu$ is supported on $\{1 \le |z| \le 2 \}$, and $F^{\dagger}(R_{2, \, \theta}) = R_{2, \, T^{-1}\theta}$.
\begin{theorem}
    $\rho(R_{2, \,(\theta_1, \theta_2)}) = \rho(R_{(\theta_1, \theta_2)}) = \rho_{\lambda}((\theta_1, \theta_2))$.
\end{theorem}
\begin{proof}
    We prove the first equality by observing $\mu\big(\CW_n(R_{2, \,(\theta_1, \theta_2)})\big) = \mu\big(\CW_n(R_{(\theta_1, \theta_2)})\big)$ for every $n \ge 0$. For every $i \ge 0$, it follows by induction that,  
    % $F^{\dagger}(R_{2, \, \theta}) = R_{2, \, T^{-1}(\theta)}$.
    % \[
    % F^{\dagger}(R_{2, \, \theta}) = f_1^{-1}(R_{2, \, \theta}) \, \bigcup  f_2^{-1}(R_{2, \, \theta}) = f_2^{-1}(R_{2, \, \theta}) = R_{2, \, T^{-1}(\theta)},
    % \]
    % since, $f_1^{-1}(R_{2, \, \theta}) = R_{2^{1/2}, \, T^{-1}(\theta)} \subset R_{2, \, T^{-1}(\theta)}$. 
    % Similarly,
    $ (F^i)^{\dagger}(R_{2, \, \theta}) = R_{2, \, T^{-i}(\theta)} = \{ z \in (F^i)^{\dagger}(R_{\theta}) \ : \ |z| \le 2\}.$
    % This follows due to the fact that $(F^i)^{\dagger}(R_{\theta}) = R_{T^{-i}(\theta)} = \{ z = re^{2\pi \iota t} \ : \ r \ge 0 \text{ and } t \in T^{-i}(\theta)\}$. Making use of these expressions, we get,
    % \[
    % (F^i)^{\dagger}(R_{2, \, (\theta_1, \theta_2)}) = R_{2, \, T^{-i}(\theta_1, \theta_2)} =  \{ z \in (F^i)^{\dagger}(R_{(\theta_1, \theta_2)}) \ : \ |z| \le 2\}.
    % \]
    First note that, for all $n \ge 0$,
    \[
    \bigcup\limits_{i=0}^{n}(F^i)^{\dagger}(R_{(\theta_1, \theta_2)}) \ = \ \bigcup\limits_{i=0}^{n}(F^i)^{\dagger}(R_{2, \, (\theta_1, \theta_2)}) \  \bigcup \  \left \{ z \in \bigcup\limits_{i=0}^{n}(F^i)^{\dagger}(R_{(\theta_1, \theta_2)}) \ : \ |z| > 2  \right \}, 
    \]
    The above equation yields a relation between $\CW_n(R_{2, \, (\theta_1, \theta_2)})$ and $\CW_n(R_{ (\theta_1, \theta_2)})$ as derived below.
    \begin{eqnarray}
    \label{eqn:union>2}
       \CW_n(R_{2, \, (\theta_1, \theta_2)}) \  & = & \ \Big[ \bigcup\limits_{i=0}^{n}(F^i)^{\dagger}(R_{2, \, (\theta_1, \theta_2)}) \Big]^c \nonumber \\
       & = & \ \Big[ \bigcup\limits_{i=0}^{n}(F^i)^{\dagger}(R_{(\theta_1, \theta_2)}) \Big]^c \  \bigcup \  \left\{ z \in \bigcup\limits_{i=0}^{n}(F^i)^{\dagger}(R_{(\theta_1, \theta_2)}) \ : \ |z| > 2  \right\} \nonumber \\
       & = & \ \CW_n(R_{ (\theta_1, \theta_2)}) \ \bigcup \ \left \{ z \in \bigcup\limits_{i=0}^{n}(F^i)^{\dagger}(R_{(\theta_1, \theta_2)}) \ : \ |z| > 2  \right \}.
    \end{eqnarray}
    Here $\CW_n(R_{ (\theta_1, \theta_2)}) \ \bigcap \ \left \{ z \in \bigcup \limits_{i=0}^{n}(F^i)^{\dagger}(R_{(\theta_1, \theta_2)}) \ : \ |z| > 2  \right \} \ = \ \emptyset $. Clearly, the second term on the RHS of Equation \ref{eqn:union>2} is of measure $0$. Hence, $\mu\big(\CW_n(R_{2, \, (\theta_1, \theta_2)})\big) = \mu\left(\CW_n(R_{ (\theta_1, \theta_2)})\right)$, which concludes the proof of the first equality. The second equality is a direct consequence of Theorem \eqref{thm:relating_erates_2_systems}.
\end{proof}

\begin{corollary}
    For any $l \ge 2$, $\rho(R_{l, \,(\theta_1, \theta_2)}) = \rho(R_{(\theta_1, \theta_2)})$.
\end{corollary}
\begin{proof}
    The proof follows by observing, for all $n \ge 0$, $\mu \Big(\bigcup\limits_{i=0}^{n}(F^i)^{\dagger}(R_{l, \, (\theta_1, \theta_2)}) \Big) = \mu \Big(\bigcup\limits_{i=0}^{n}(F^i)^{\dagger}(R_{2, \, (\theta_1, \theta_2)}) \Big)$ and hence,
    \[ 
    \mu \Big( \CW_n(R_{l, \, (\theta_1, \theta_2)}) \Big) = \mu \Big( \CW_n(R_{2, \, (\theta_1, \theta_2)}) \Big) = \mu\big(\CW_n(R_{ (\theta_1, \theta_2)})\big) \ \ \ \ \text{for all }\ \ n \ge 0 .
    \]
\end{proof}

\begin{corollary}
    For any $l < 2$, $\rho(R_{l, \,(\theta_1, \theta_2)}) \le \min \{ \log 2, \ \rho(R_{(\theta_1, \theta_2)})\}$
\end{corollary}

% \textbf{Comment of radial regions of radius smaller than 2 + Fat arcs? - I think let us keep all this for later?}.\\

\begin{remark}\label{rem:deg_d}
    All the techniques developed so far can be adapted in analogous manner (with appropriate modification) to obtain results regarding escape dynamics for correspondences derived for the rational semigroup $G_{(d,\, a)}$, where $d \ge 2$ and $a \in \C$ with $|a| > 1$. To give a flavour of these results, we state some of them below.

    \begin{theorem}\label{thm:deg_d} Let $\mu_{(d,\, a)}$ be the Dinh-Sibony measure given in Equation \eqref{eq:Dinh-Sibony_deg_d} and $\rho_{d}(H)$ denote the escape rate into a hole $H$ with respect to $\mu_{(d,\, a)}$. Then, we have the following result.
        \begin{enumerate}
            \item $\rho(J_{G_{(d,\, a)}}) = \rho(J^{c}_{G_{(d,\, a)}}) = \infty$.
            \item For $q \ge 2$, any hole of the type $H = \left\{ |z| < |a|^{i/d^q} \right\}$ for $0 \le i \le d^q-1$, or $H = \left\{ |z| > |a|^{j/d^q} \right\}$ for $1 \le j \le d^q$ has escape rate $\rho_d(H) = \log d$.
            \item Any hole $H \subset J_{G_{(d,\, a)}}$ bounded away from at least one of the two boundaries of $J_{G_{(d,\, a)}}$ with $\mu_{(d,\, a)}(H) > 0$ satisfies $\rho_{d}(H) \le \log d $.
            \item If $H = \{ |z| < |a|^{-l}\}$ or $H = \{ |z| > |a|^{1+l}\}$ for some $l \ge 0$, then $\rho_{d}(H) = \log d$.
            \item Let $T_d: [0,1) \to [0,1)$ be given by $T_d(x) := d\cdot x \, \mod 1$, and $\rho_{\lambda}^{T_d}(\cdot)$ denote the escape rate with respect to the one-dimensional Lebesgue measure $\lambda$ for the transformation $T_d$. Then,  
            \[\rho(R_{(\theta_1, \, \theta_2)}) = \rho(R_{l, (\theta_1, \, \theta_2)}) = \log d \quad \ \text{for } l \ge |a|.
            \]
        \end{enumerate}
    \end{theorem}
    
\end{remark}

% \textbf{Comment on the radial hole and its connection with the doubling map thm on return times from Bunimovic} \\

% \textbf{Intuition regarding what the escape rate removes from the system - entropy is log d2 but escape rate is log d. so log d portion is going away.}

\medskip

\section{Concluding remarks and future directions}\label{sec:conclusion}

This paper takes one of the first steps towards developing a theory of open dynamics for holomorphic correspondences. Upon establishing a general framework for open dynamics in the setting of multi-valued maps, we have also investigated in great detail, a correspondence induced by rational semigroup of degree 2. The holes considered include disks and complements of disks, annular sectors, and bounded or unbounded wedge-shaped regions in $\widehat{\C}$. The choice of geometry and location of the hole in conjunction with the underlying dynamics, gives rise to varied range of escape phenomena. A particularly striking finding of this study is that even measure-zero holes can give rise to a non-zero escape rates when the dynamics is governed by holomorphic correspondences.\\

By this attempt, we have only scratched the surface of a new area in theory of open dynamical systems dealing with holomorphic correspondences. This work naturally opens up several directions for further investigation. One of the primary challenges we faced in the process, due to the multi-valued nature of the underlying dynamics, was to develop an appropriate notion of survival. A more general notion of survival than what we have discussed in this work, can be explored via the orbit-space representation of the underlying system through symbolic dynamics. Technically, such representation considers every orbit in the space as a different entity. With such representation and using the dynamics of left shift map, one can define a notion of survival for orbits in general. In particular, it would be worth understanding under what conditions the two formulations yield the same escape rate and when they differ. The orbit-space representation can be useful to study escape through more general holes. Another interesting question that arises is to relate the escape rate through a hole and spectral radius of perturbed transfer operator for the open correspondence. This will require tools from thermodynamic formalism and orbit space representation of the correspondence as well. These questions will be addressed in subsequent works.   \\

% Some successful attempts have been made towards dropping the Markov condition on a hole. In such cases, open system can be considered as a perturbation of the closed system. Escape rate is found to be the spectral radius of the perturbed transfer operator for the open system. Stability of the spectrum of the transfer operator under perturbation {\bf cite} turns out to be a crucial result in this process.

% \textbf{Taken from Intro - maybe give a hint about orbit space thing as future direction?}

% (A slightly more general notion) The multi valued nature of a correspondence enables us to consider yet another notion of a point surviving at time $n$. In that situation it suffices for at least one orbit branch to survive until time $n$. We briefly study about this in Section \ref{sec:4}. 

% However, dealing with this notion proves to be more challenging from computational perspective and requires a new set of tools to obtain general results in this direction. A thorough treatment of this topic is beyond the scope of the present paper and will be addressed in a subsequent work.)

% \printbibliography[heading=bibintoc,title=References]
\bibliography{bib1}
\bibliographystyle{acm}
\thispagestyle{empty}

\end{document}